\documentclass[11pt,a4paper]{article}
\usepackage[T1]{fontenc}
\usepackage{lmodern,amsmath,amssymb,amsthm,microtype}
\usepackage[margin=27mm]{geometry}
\usepackage[hidelinks]{hyperref}
\DeclareMathOperator{\Cone}{Cone}
\newtheorem*{maintheorem}{Main Theorem}
\newtheorem{theorem}{Theorem}[section]
\newtheorem{lemma}[theorem]{Lemma}
\theoremstyle{definition}
\newtheorem{statement}[theorem]{Statement}
\newcommand{\papertitle}{On the nonuniversality of Turing equivalence}
\newcommand*{\paperauthors}{Tomasz Steifer}
\newcommand*{\paperaffiliation}{}
\title{\papertitle}
\author{\paperauthors\ifx\paperaffiliation\empty\else\\[2pt]{\small\paperaffiliation}\fi}
\date{}
\hypersetup{pdftitle={\papertitle},pdfauthor={\paperauthors}}
\begin{document}
\maketitle
\begin{abstract}
We prove in ZF with dependent choice that the range of every countable-to-one Borel map preserving Turing equivalence meets every Turing cone. This implies that the disjoint union of two copies of Turing equivalence does not Borel reduce to one copy. Consequently, Turing equivalence is not a universal countable Borel equivalence relation.
\end{abstract}

Kechris asked whether Turing equivalence is universal among countable Borel equivalence relations~\cite{kechris}. Dougherty and Kechris~\cite[\S 2]{dk} proved that Martin's conjecture implies nonuniversality. Alternatively, is it enough to assume that the range of every countable-to-one Borel map preserving Turing equivalence meets every Turing cone (a property which we call 'range cofinality' here). Section~\ref{sec:two-rows} recalls how nonuniversality follows from range cofinality. Section~\ref{sec:cofinal} proves range cofinality in ZF with dependent choice.
\begin{maintheorem}
In $\mathsf{ZF}+\mathsf{DC}$, the disjoint union of two copies of Turing equivalence does not Borel reduce to Turing equivalence. Hence Turing equivalence is not a universal countable Borel equivalence relation.
\end{maintheorem}

\section{Preliminaries}\label{sec:prelim}

We work in Zermelo--Fraenkel set theory with dependent choice
($\mathsf{ZF}+\mathsf{DC}$). Dependent choice says that if every element
of a nonempty set has a successor under a given relation, then from any
starting element one can form an infinite sequence in which each term
is a successor of the preceding one.

\paragraph{Turing degrees and cones.}
A \emph{real} is an element of Cantor space $R=2^{\mathbb N}$, that is,
an infinite binary sequence with positions numbered from $0$.
We write $x\le_T y$ if a program, allowed to query the bits of $y$,
halts on each input $n$ and returns $x(n)$. We call $y$ the
\emph{oracle} for that computation. Two reals are \emph{Turing equivalent},
written $x\equiv_T y$, if $x\le_T y$ and $y\le_T x$. The equivalence
class of $x$ is its \emph{Turing degree}. Every member of the class is
computed by one of the countably many programs with oracle $x$, so each
degree is countable. The \emph{join} $u\oplus v$ interleaves the bits of
$u$ and $v$, with $u$ in the even positions and $v$ in the odd positions.

The \emph{cone} above $b$ is $\Cone(b)=\{x:b\le_T x\}$.
The \emph{Turing saturation} of $A\subseteq R$, written $[A]_T$, is
the union of the Turing degrees that meet $A$. Thus $y\in[A]_T$ exactly
when $y\equiv_T x$ for some $x\in A$. A set is \emph{Turing invariant}
if it contains the whole degree of each of its members.

\paragraph{Borel sets, maps, and reductions.}
For a finite binary word $p$, the \emph{cylinder} $[p]$ consists of all
reals whose first $|p|$ bits form $p$, where $|p|$ is the length of $p$.
The open sets in Cantor space are the unions of cylinders, and the closed
sets are their complements. A set $K$ is \emph{compact} if every family
of open sets covering $K$ has a finite subfamily covering $K$. In Cantor
space the compact sets are exactly the closed sets.

A $\sigma$-algebra on $X$ is a family of subsets of $X$ that contains
$X$ and is closed under complements and countable unions. The Borel sets of
a topological space form the smallest $\sigma$-algebra containing its
open sets. A \emph{standard Borel space} is a set equipped with a
$\sigma$-algebra that corresponds, under a bijection, to the Borel sets
of a Borel subset of a complete separable metric space.
A map $h:X\to Y$ is \emph{Borel} if $h^{-1}(B)$ is Borel in $X$ for
every Borel set $B$ in $Y$. If the Borel sets of $Y$ come from a
topology, it suffices to check this for open $B$. The \emph{fiber} of $h$ over a
point $y\in Y$ is $h^{-1}(\{y\})=\{x\in X:h(x)=y\}$. The map is
\emph{countable-to-one} if each fiber is at most countable.

Let $\sim_X$ and $\sim_Y$ be equivalence relations on $X$ and $Y$.
A \emph{homomorphism} $g:X\to Y$ satisfies
$u\sim_X v\Rightarrow g(u)\sim_Y g(v)$. In particular, a map
$f:R\to R$ \emph{preserves Turing equivalence} if
$u\equiv_T v\Rightarrow f(u)\equiv_T f(v)$. Such a map is also called
Turing invariant. A \emph{Borel reduction}
from $\sim_X$ to $\sim_Y$ is a Borel map $g:X\to Y$ such that
\[
 u\sim_X v \quad\Longleftrightarrow\quad g(u)\sim_Y g(v)
 \qquad(u,v\in X).
\]
We write $(\sim_X)\le_B(\sim_Y)$ when such a map exists. An equivalence
relation on a standard Borel space $X$ is a \emph{countable Borel
equivalence relation} if its graph $\{(u,v)\in X^2:u\sim_X v\}$ is Borel
and each equivalence class is countable. It is \emph{universal} if
every countable Borel equivalence relation admits a Borel reduction to it.

\paragraph{Countable sections.}
Let $X,Y$ be standard Borel spaces and $P\subseteq X\times Y$ a Borel
set. The \emph{section} of $P$ at $x$ is $P_x=\{y:(x,y)\in P\}$.
The \emph{projection} onto $X$ is the set of $x$ for which $P_x$ is
nonempty. The \emph{Lusin--Novikov theorem} says that if each $P_x$ is
at most countable, then the projection is Borel and there are Borel
functions $g_n:D_n\to Y$ on Borel domains $D_n\subseteq X$ such that
\[
 P_x=\{g_n(x):n\in\mathbb N,\ x\in D_n\}\qquad(x\in X).
\]
Thus the defined values of the functions at $x$ list all members of
$P_x$~\cite[Theorem~18.10]{classical}. For $P\subseteq R^2$ both
assertions hold in $\mathsf{ZF}+\mathsf{DC}$~\cite[Exercises~4F.6
and~4F.17 and \S 7F]{moschovakis}.

Apply the theorem to a countable-to-one Borel map $h:X\to Y$ by taking
$P=\{(y,x)\in Y\times X:h(x)=y\}$. This is the preimage of the Borel
set of equal pairs $\{(v,v):v\in Y\}$ under the Borel map
$(y,x)\mapsto(y,h(x))$, so $P$ is Borel. Its section at $y$ is precisely
the fiber $h^{-1}(\{y\})$, so the projection onto $Y$, the range
$\operatorname{ran}(h)=\{h(x):x\in X\}$, is Borel. Here the functions
$g_n$ have domains $D_n\subseteq Y$ and values in $X$. The Borel sets
\[
 X_n=\{x:h(x)\in D_n\ \text{and}\ g_n(h(x))=x\}
\]
cover $X$, since the functions list every member of each fiber. If
$x,x'\in X_n$ have the same output $y$, then both equal $g_n(y)$.
Thus $h$ is injective on each $X_n$.

We also need the Turing saturation of a Borel set to be Borel. First,
the relation $x\le_T y$ is Borel in $(x,y)$. For a fixed program and a
fixed input $n$, halting with answer $x(n)$ is an open condition on
$(x,y)$, since the computation reads only finitely many bits of $y$.
Intersect over $n$ and take the union over programs to get the graph
of $\le_T$. Requiring reducibility in both directions gives the Borel
graph of $\equiv_T$. Now if $A\subseteq R$ is Borel, so is
$P=\{(y,x):x\in A,\ x\equiv_T y\}$. Its section at $y$ is the
intersection of $A$ with the degree of $y$, hence is countable.
By Lusin--Novikov the projection onto the $y$-coordinate is Borel.
This projection is precisely $[A]_T$.

\paragraph{Measure on Cantor space.}
Write $\lambda$ for Lebesgue measure on Cantor space. Under $\lambda$
the bits are independent and each is equally likely to be $0$ or $1$,
so $\lambda([p])=2^{-|p|}$ for every finite word $p$. The binary
expansion map $x\mapsto\sum_{n=0}^{\infty}x(n)2^{-(n+1)}$ sends
$\lambda$ to Lebesgue measure on $[0,1]$.

Let $\nu$ be any Borel probability measure on $R$. Given a Borel set
$A\subseteq R$ and $\varepsilon>0$, there is a finite union of
cylinders $V$ with $\nu(A\mathbin{\triangle}V)<\varepsilon$. Here
$A\mathbin{\triangle}V$ is the set of reals belonging to exactly one
of $A$ and $V$. To see why the approximation exists, consider the
family of Borel sets that admit such a $V$ for every $\varepsilon>0$.
It contains the cylinders and is closed under complements, since the
complement of a finite union of cylinders is again a finite union of
cylinders. It is closed under finite unions because membership in a
union can differ from membership in its approximation only where at
least one of the individual sets differs from its approximation. Now let
$A=\bigcup_n A_n$ with every $A_n$ in the family. The finite unions
$C_m=\bigcup_{n<m}A_n$ increase to $A$, so choose $m$ with
$\nu(A\setminus C_m)<\varepsilon/2$. By the finite union case, choose
a finite union of cylinders $V$ with
$\nu(C_m\mathbin{\triangle}V)<\varepsilon/2$. Then
$\nu(A\mathbin{\triangle}V)<\varepsilon$. The family is therefore a
$\sigma$-algebra containing all cylinders, so it contains every Borel set.

\begin{lemma}\label{lem:finite-table}
Let $\nu$ be a Borel probability measure on Cantor space,
and let $h:2^{\mathbb N}\to\mathbb N$ be Borel. For every $\varepsilon>0$
there exist an integer $N\ge0$ and a table assigning a natural number
to each binary word of length $N$ such that, on a set of $\nu$-measure
greater than $1-\varepsilon$, the table returns $h(y)$ from the first
$N$ bits of $y$.
\end{lemma}
\begin{proof}
Since $h$ takes values in $\mathbb N$, the sets $\{y:h(y)\le M\}$
increase to $R$. Choose $M$ so that $\nu(\{y:h(y)>M\})<\varepsilon/2$.
For each $k=0,\ldots,M$, put $A_k=\{y:h(y)=k\}$. This set is Borel,
so we can choose a finite union of cylinders $V_k$ with
$\nu(A_k\mathbin{\triangle}V_k)<\varepsilon/(2(M+1))$.

Choose $N$ at least as large as the lengths of all the words defining
these cylinders. The first $N$ bits of $y$ then determine membership
in every $V_k$. The table returns the least $k\le M$ for which
$y\in V_k$, or $0$ if there is none. If the table returns a number
different from $h(y)$, then $y$ belongs to
\[
 \{y:h(y)>M\}\ \cup\ \bigcup_{k=0}^{M}(A_k\mathbin{\triangle}V_k).
\]
Indeed, outside this union $h(y)\le M$, and for each $k\le M$ we have
$y\in V_k$ exactly when $h(y)=k$. The sole matching index is therefore
$h(y)$. The displayed union has measure less than
$\varepsilon/2+(M+1)\varepsilon/(2(M+1))=\varepsilon$.
\end{proof}

\section{From range cofinality to nonuniversality}\label{sec:two-rows}

\begin{statement}[Range Cofinality]\label{st:range}
Every countable-to-one Borel map $f:R\to R$ that preserves Turing
equivalence has range meeting every Turing cone. Equivalently, for each such $f$,
\begin{equation*}
  \forall b\in R\ \exists x\in R\quad b\le_T f(x). \tag{RC}\label{eq:cofinal}
\end{equation*}
\end{statement}

% Section~\ref{sec:cofinal} proves Range Cofinality. It also follows from the
% Borel form of Part~I of Martin's conjecture~\cite[Theorem~2.1]{thomas}.

In the disjoint union of two copies of $R$, a point is a pair $(i,x)$.
The first coordinate $i\in\{0,1\}$ specifies the copy, and $x$ is a
real in that copy. Write $E$ for the equivalence relation defined by
\[
 (i,x)\mathrel E(j,u)\quad\Longleftrightarrow\quad
       i=j\ \text{and}\ x\equiv_T u .
\]
The class of $(i,x)$ consists of the pairs $(i,u)$ with $u$ in the
Turing degree of $x$, so it is countable. The graph of $E$ is Borel
because equality of the copy indices and Turing equivalence of the
reals are both Borel conditions.

\begin{theorem}[{essentially Dougherty--Kechris~\cite[\S 2]{dk}, see also Thomas~\cite[Corollary~2.2]{thomas}}]\label{thm:two-copy}
In $\mathsf{ZF}+\mathsf{DC}$, Range Cofinality implies $E\not\le_B(\equiv_T)$ and hence the nonuniversality of Turing equivalence.
\end{theorem}
\begin{proof}
Assume Range Cofinality, and suppose $g:\{0,1\}\times R\to R$ is a
Borel reduction from $E$ to $\equiv_T$. Fixing the copy index gives
two maps $f_0(x)=g(0,x)$ and $f_1(x)=g(1,x)$. Each is Borel because
$x\mapsto(i,x)$ is continuous and $g$ is Borel. Within copy $i$
the defining property of $g$ reads
\[
   x\equiv_T u \quad\Longleftrightarrow\quad f_i(x)\equiv_T f_i(u).
\]
The forward implication says that $f_i$ preserves Turing equivalence.
For countability of the fibers, fix an output $y=f_i(u)$. Every $x$
in its fiber satisfies $f_i(x)=f_i(u)$, so the reverse implication
puts $x$ in the countable Turing degree of $u$. Hence Range Cofinality
applies to each $f_i$. For every $b$ there are reals $x_0,x_1$ such
that $f_0(x_0)$ and $f_1(x_1)$ both belong to $\Cone(b)$.

Let $S=[\operatorname{ran}(f_0)]_T$. This set is Turing invariant by
definition of saturation. By Section~\ref{sec:prelim}, the countable-to-one
Borel map $f_0$ has Borel range, and its saturation $S$ is also Borel.
Every $f_0(u)$ belongs to $S$.
If some $f_1(x)$ belonged to $S$, then $g(1,x)\equiv_T g(0,u)$ for
some $u$. Since $g$ is a reduction, we would have $(1,x)\mathrel E(0,u)$,
which requires $1=0$. Thus every $f_1(x)$ belongs to $R\setminus S$.
For each $b$, the two outputs in $\Cone(b)$ found above give one point
of $S$ and one point of $R\setminus S$ in that cone.

Martin's Borel cone theorem says that for every Borel Turing-invariant
set $A\subseteq R$, some cone is contained in $A$ or in
$R\setminus A$~\cite{martin-cones,martin-borel}.\footnote{For this formulation see Thomas~\cite[\S 1]{thomas}.
The Borel determinacy used to prove the cone theorem holds in
$\mathsf{ZF}+\mathsf{DC}$ by Moschovakis~\cite[Exercise~7F.1(iv) and
Theorem~7F.2]{moschovakis}.}
Apply the theorem to $S$. A cone contained in $S$ would avoid
$R\setminus S$, and a cone contained in $R\setminus S$ would avoid $S$.
Both possibilities contradict the fact that every cone meets both sets. Therefore
$E\not\le_B(\equiv_T)$. Since $E$ is a countable Borel equivalence
relation, it follows that Turing equivalence is not universal.
\end{proof}

\section{A direct proof of range cofinality}\label{sec:cofinal}

\begin{lemma}\label{lem:direct-range}
In $\mathsf{ZF}+\mathsf{DC}$, let $f$ be a countable-to-one Borel
homomorphism from $\equiv_T$ to itself. For every real $b$,
\[
  \lambda\{z:b\le_T f(b\oplus z)\}>7/8 .
\]
In particular, taking any such $z$ gives an input $x=b\oplus z$ witnessing Range Cofinality.
\end{lemma}

For fixed $b$, the set $\{z:b\le_T f(b\oplus z)\}$ is Borel. It is
the preimage of the Borel relation $\le_T$ from Section~\ref{sec:prelim}
under the Borel map $z\mapsto (b,f(b\oplus z))$.

\paragraph{What's the game plan?}
Fix $f$ and $b$, and choose the bits of $z$ by fair coin flips.
Use a fixed computable bijection between $\mathbb N$ and
$\mathbb Z\times\mathbb Q$ to index the bits of any real $w$. Write
$w(k,h)$ for the bit in row $k$, column $h$.
Integer row indices make the upward shift reversible. It moves row $1$
to row $0$ and row $0$ to row $-1$, so shifting back restores every row.
Rational column indices let us stretch or compress intervals of columns
while preserving their order. For example, $h\mapsto 1/64+63h$ sends
the rational columns in $[0,1/64)$ bijectively onto those in $[1/64,1)$.
The order matters in Section~\ref{sec:column-estimate}, where we reveal
a finite set of columns from left to right and need each permutation
to preserve that order.

Set $b(k)=0$ for $k<0$.
Form $z'$ by flipping every bit in row $k$ of $z$ exactly when $b(k)=1$.
From either $b\oplus z$ or $b\oplus z'$ we can read $b$ in the even
positions. Flipping the rows specified by $b$ takes $z$ to $z'$ and
$z'$ back to $z$, so the two inputs compute one another.
Their outputs under $f$ therefore have the same Turing degree, so it
suffices to read $b$ from the two outputs together.

Write $F(w)=f(b\oplus w)$. In front of $F(w)$ put a finite word, its
\emph{tag}. The first bit of the tag is $w(0,0)$. The rest encodes an
integer that distinguishes $w$ from the other reals with the same
output $F(w)$. Section~\ref{sec:local-read} constructs this label.
Write $D(w)$ for the tag followed by $F(w)$. For each fixed $w$ its
tag can be stored in a program, so $D(w)\equiv_T F(w)$. The first
bits of $D(z)$ and $D(z')$ differ exactly when $b(0)=1$, so comparing
them gives $b(0)$.

For a moment, write $w^\uparrow$ for the real obtained by shifting the rows of
$w$ up one place. Suppose a table could always select, from a prefix
of $D(w)$, a program that computes $D(w^\uparrow)$ with oracle $D(w)$.
Apply the table to $D(z)$ and $D(z')$. Comparing the first bits of
$D(z^\uparrow)$ and $D((z')^\uparrow)$ would give $b(1)$, since row one now occupies
row zero. For the next lookup, the two selected programs supply the
prefixes of these two tagged outputs that the table reads. The programs selected by these
two new lookups would then give the first bits after two shifts, whose
comparison gives $b(2)$. Repeating this step would read every bit of $b$.

Unfortunately, we do not have such a table. Not all is lost though. In fact, we have assumed enough about $f$ to guaranty a table that is correct with high probability. Lemma~\ref{lem:finite-table} gives such a table. Since the table can err we need some additional trick. To this end, we use
$64$ shuffles, each shifting the rows up one place and permuting the
columns. Call $w$ the \emph{parent} and each of its $64$ shuffled reals
a \emph{child} of $w$. Each shuffle gives a a pair of children by
acting on both $z$ and $z'$. If the shuffle puts column $h$ in
column zero, the first tag bits of these two children are $z(1,h)$
and $z'(1,h)$. They differ exactly when $b(1)=1$. With probability
greater than $31/32$ over the choice of $z$, one lookup on $D(z)$
returns all $64$ child tags and the index of a program that, with oracle
$F(z)$, reads $F(w)$ for each child $w$ of $z$. Prefixing $F(w)$ with
the tag returned for $w$ gives $D(w)$ for the next lookup.

To read a later bit, the decoder looks up the tagged outputs of both
parents. It runs a copy of itself on each of the $64$ child pairs and
returns a bit as soon as $33$ pairs report it. A wrong program index
for one parent can affect all $64$ children. Since $z'$ has the same
distribution as $z$, the chance that either lookup gives an incorrect
tag or program index is less than $2/32$. If both lookups supply the
intended child oracles, failure on a given bit requires at least $32$
child pairs to return the opposite bit or never halt on that query.
Section~\ref{sec:read-rows} uses Lemma~\ref{lem:swaps} and the parent
lookup bound to estimate the chance that the decoder gives a wrong
answer or never halts on at least one of the first $n$ bits of $b$.
For every $n$, this chance is at most four times the probability of a
wrong lookup on one parent, hence less than $1/8$.

\subsection{Tags, shuffles, and the finite table}\label{sec:local-read}

\paragraph{The tagged output.}
The map $F:z\mapsto f(b\oplus z)$ is Borel and countable-to-one,
since $z\mapsto b\oplus z$ is a continuous injection. By Lusin--Novikov
(Section~\ref{sec:prelim}), there are partial Borel functions
$g_0,g_1,\ldots$ such that for each $y$ the defined values $g_i(y)$,
as $i$ varies, are exactly the reals $z$ with $F(z)=y$.
Give $z$ the least label $i$ for which $g_i(F(z))=z$,
and denote it by $\ell(z)$. The label is a Borel function of $z$,
since each condition $g_i(F(z))=z$ is Borel. Encoding the label by
$\ell(z)$ zeros followed by a one gives
\[
 D(z)=\underbrace{z(0,0)\;0^{\ell(z)}1}_{\text{tag }\tau(z)}\;F(z).
\]
The label and $y=F(z)$ determine $z=g_{\ell(z)}(y)$, so $D$ is a
Borel injection. From $D(z)$ a program obtains $F(z)$ by skipping the
first bit, scanning past the next $1$, and reading the remaining tail.
Conversely, for each fixed $z$, a program with $\tau(z)$ stored in it
can prefix $\tau(z)$ to $F(z)$. Thus $D(z)\equiv_T F(z)$ for each $z$.

\paragraph{The shuffles.}
The integer row indices allow us to shift the rows in either direction.
Given any $64$ computable permutations $p_0,\ldots,p_{63}$ of the
rational columns, define the children of $z$ by
\[
 (L_s z)(k,h)=z(k+1,p_s(h)),\qquad s=0,\ldots,63.
\]
The first bit of the tag for $L_s z$ is therefore $z(1,p_s(0))$.
Each $L_s$ permutes the bit positions computably and has a computable
inverse. Thus $L_s z\equiv_T z$ and $L_s$ preserves $\lambda$.

\begin{lemma}\label{lem:swaps}
There exist $64$ such column permutations for which every Borel set $B\subseteq R$ of measure $q\le 1/8$ satisfies
\[
 \lambda\{z:\#\{s:L_s z\in B\}\ge32\}\le q/2 .
\]
\end{lemma}

Fix the shuffles of Lemma~\ref{lem:swaps}. We prove the estimate in
Section~\ref{sec:column-estimate}.

\begin{lemma}\label{lem:child-outputs}
There are an oracle program $Q$ and a Borel set $U$ of measure
$\delta<1/32$ with the following property. For every $z\notin U$,
program $Q$ with oracle $D(z)$ halts on each query $(s,j)$ and returns
bit $j$ of the tagged output of child $s$. In symbols,
\[
 Q^{D(z)}(s,j)=D(L_s z)(j)\qquad(s=0,\ldots,63,\ j\in\mathbb N).
\]
\end{lemma}
\begin{proof}
Since $b\oplus z\equiv_T b\oplus L_s z$ and $f$ preserves Turing
equivalence, $F(z)$ computes each $F(L_s z)$. For fixed $z$, one program
can select among the $64$ computations by $s$. Let $e(z)$ be the least
index of a program that, with oracle $F(z)$, returns $F(L_s z)(j)$ on
every query $(s,j)$. To compute the tagged outputs of all $64$ children,
we want to know this index and the tag of each child. Put
\[
 H(z)=\bigl(e(z),\tau(L_0z),\ldots,\tau(L_{63}z)\bigr).
\]
Fix a computable bijection, with computable inverse, between these
tuples of an index and $64$ finite binary words and the natural numbers.
To see that $e(z)$ is Borel in $z$, fix a program, a query $(s,j)$,
and a bit $a$. The set of oracles on which the program halts on this
query with answer $a$ is open, since a halting computation reads
finitely many bits. Its preimage under $F$ is Borel. Intersect it with
$\{z:F(L_s z)(j)=a\}$, also Borel, and take the union over $a=0,1$.
This gives precisely the set of $z$ on which the program returns
$F(L_s z)(j)$. Intersect over the queries to get the Borel set for
which this program returns the required bit on every query. Removing the sets for all
smaller indices gives the set where $e(z)$ equals its index.
The child tags are Borel functions of $z$ as well.

The table reads a prefix of the tagged output $D(z)$.
To apply Lemma~\ref{lem:finite-table}, we therefore express the code
of $H(z)$ as a Borel function $h$ of $D(z)$. Write $u=a0^i1y$ if its
first bit is $a$, followed by $i$ zeros, a $1$, and the tail $y$.
For such a $u$, put $h(u)$ equal to the code of $H(g_i(y))$ whenever
$g_i(y)$ is defined, with a default code in all other cases. On each
cylinder $[a0^i1]$ the tail $y$ depends continuously on $u$ and $g_i$ is
Borel on its domain. Thus $h$ is Borel. When $u=D(z)$, its label is
$i=\ell(z)$ and its tail is $y=F(z)$, so $g_i(y)=z$ and $h(D(z))$
is the code of $H(z)$. Apply Lemma~\ref{lem:finite-table} with
$\nu(A)=\lambda(\{z:D(z)\in A\})$ and $\varepsilon=1/32$. Let $N$ be
the prefix length given by that lemma. Write $T(u)$ for the tuple coded
by the number the table returns on the first $N$ bits of $u$. Then
\[
  U=\{z:T(D(z))\ne H(z)\},\qquad \delta=\lambda(U)<1/32 .
\]

For fixed $f$ and $b$, we use this one table and prefix length at every
depth. Fix any finite sequence of shuffles and let $L$ be their
composition. Both $Lz$ and $Lz'$ have distribution $\lambda$, since
each shuffle and the row flips defining $z'$ preserve $\lambda$. Thus
for either $w=Lz$ or $w=Lz'$ the probability that
$T(D(w))\ne H(w)$ is exactly $\delta$. This gives the error probability
 for each fixed lookup. 
 % Section~\ref{sec:read-rows} uses
% Lemma~\ref{lem:swaps} to bound the probability that at least $32$ child
% pairs fail on a prefix.

To answer $(s,j)$, program $Q$ looks up
$T(D(z))=(e,\sigma_0,\ldots,\sigma_{63})$. If $j$ is less than the
length $|\sigma_s|$ of the word $\sigma_s$, it returns bit $j$ of that word.
Otherwise the requested bit lies past the tag. To obtain it, \(Q\) uses \(F(z)\) as oracle and asks program \(e\) for bit \(j-|\sigma_s|\) of child \(s\)’s output.
Each time $e$ asks for bit $k$ of $F(z)$, $Q$ reads bit
$|\tau(z)|+k$ of $D(z)$. Outside $U$, $\sigma_s=\tau(L_s z)$ and $e=e(z)$,
so the two cases read the tag and the following output $F(L_s z)$,
respectively.
\end{proof}

\subsection{Decoding a prefix of \texorpdfstring{$b$}{b}}\label{sec:read-rows}

\begin{proof}[Proof of Lemma~\ref{lem:direct-range}]
Write $Q^u(s,k)$ for the computation of the program from
Lemma~\ref{lem:child-outputs} with oracle $u$ on query $(s,k)$.
Given oracles $u,v$, the decoder answers query $0$ with $1$ if
$u(0)\ne v(0)$ and $0$ otherwise. On query $j+1$ it starts $64$
simulations of itself on query $j$, taking turns running a step of
each. When simulation $s$ requests bit $k$ of its first or second
oracle, the decoder runs $Q^u(s,k)$ or $Q^v(s,k)$, respectively.
If that computation never halts, only the simulation waiting for it
stalls. If it returns a value other than $0$ or $1$, discard that
simulation. Each simulation that returns a bit casts one vote for
that bit. The decoder returns the first bit to receive $33$ votes. If
neither bit receives $33$ votes, the decoder never halts.

The index $m$ specifies where to start reading $b$. For $m\in\mathbb N$,
let $z^{(m)}$ be $z$ with row $k$
flipped whenever $b(m+k)=1$. Thus $z^{(0)}=z'$, and query $0$ on
$D(z),D(z^{(m)})$ reads $b(m)$. Each shuffle satisfies
\[
 L_s(z^{(m)})=(L_s z)^{(m+1)} .
\]
Both sides take row $k$ from row $k+1$ of $z$ and flip it exactly
when $b(m+k+1)=1$.

\emph{The error bound for $n$ consecutive bits.} Let $E_{m,n}$ be the set of reals
$z$ for which, given $D(z)$ and $D(z^{(m)})$, the decoder fails to
return $b(m+j)$ on at least one query $j<n$. Failure includes a wrong
answer and a computation that never halts. For fixed $m,j$, the pairs
of oracles on which the decoder halts with answer $b(m+j)$ form an
open set. The map $z\mapsto(D(z),D(z^{(m)}))$ is Borel, so the set
of $z$ on which any of these $n$ queries fails is Borel.
We prove by induction on $n$ that $\lambda(E_{m,n})\le4\delta$ for
every $m$. For $n=0$ the sets are empty.

Membership of $L_s z$ in $E_{m+1,n}$ is defined using the tagged
outputs of the child pair. The recursive call reads its oracles through $Q$. If
$z\notin U$ and $z^{(m)}\notin U$, Lemma~\ref{lem:child-outputs}
and the shift identity give, for every $s$,
\[
 \bigl(Q^{D(z)}(s,\cdot),\,Q^{D(z^{(m)})}(s,\cdot)\bigr)
 =\bigl(D(L_s z),\,D((L_s z)^{(m+1)})\bigr).
\]
Thus, when both parents are outside $U$, the simulation for each
$L_s z$ outside $E_{m+1,n}$ returns $b(m+1+j)$ on every child
query $j<n$. If at least $33$ children
lie outside that set, those same children vote for $b(m+1+j)$ on
each parent query $j+1$, for $j<n$.
Query $0$ always returns $b(m)$. Thus
\[
 E_{m,n+1}\subseteq U\cup\{z:z^{(m)}\in U\}
 \cup\bigl\{z:\#\{s:L_s z\in E_{m+1,n}\}\ge32\bigr\}.
\]

Both $z$ and $z^{(m)}$ have distribution $\lambda$, since flipping
prescribed bits preserves $\lambda$. The first two sets on the right
therefore each have measure $\delta$. By induction
$\lambda(E_{m+1,n})\le4\delta<1/8$. Apply Lemma~\ref{lem:swaps}
to $E_{m+1,n}$ to bound the probability that at least $32$ children
belong to it. Adding this to the two parent error probabilities gives
\[
 \lambda(E_{m,n+1})\le \delta+\delta+\tfrac12\lambda(E_{m+1,n})
        \le 4\delta .
\]

The sets $E_{0,n}$ increase with $n$, so their union has measure at
most $4\delta$. Outside that union the decoder reads all of $b$ from
$D(z)$ and $D(z')$. Put $x=b\oplus z$ and $x'=b\oplus z'$.
Because $x\equiv_T x'$ and $f$ preserves Turing equivalence,
\[
 b\le_T D(z)\oplus D(z')\equiv_T f(x)\oplus f(x')\equiv_T f(x).
\]
Thus $\{z:b\le_T f(b\oplus z)\}$ contains the complement of
$\bigcup_n E_{0,n}$ and has measure at least $1-4\delta>7/8$.
\end{proof}

\subsection{Proof of the column-swap estimate}\label{sec:column-estimate}

Divide each unit interval $[t,t+1)$, $t\in\mathbb Z$, into $64$ equal
half-open intervals and color them $0,\ldots,63$ from left to right.
Write $\operatorname{col}(h)$ for the color of the interval containing
the rational column $h$.

\begin{lemma}\label{lem:column-colors}
For each $s=0,\ldots,63$ there is an increasing computable permutation
$p_s$ of $\mathbb Q$, with computable inverse, such that for every
column $h$ of child $s$,
\[
  \operatorname{col}\bigl(p_s(h)\bigr)=s
      \quad\Longleftrightarrow\quad \operatorname{col}(h)\ne s .
\]
Here $p_s(h)$ is the parent column from which child $s$ reads column $h$.
\end{lemma}
\begin{proof}
Fix $s$. For each integer $t$, the interval of color $s$ starts at
$a_t=t+s/64$ and ends at $d_t=a_t+1/64$, with the right endpoint
excluded. Send $a_t$ to $d_t$ and $d_t$ to $a_{t+1}$, and interpolate
linearly between consecutive endpoints. This sends $[a_t,d_t)$ onto
the gap $[d_t,a_{t+1})$ to its right, and sends that gap onto
$[a_{t+1},d_{t+1})$.
The gap consists of the other $63$ colors. These linear maps and
their inverses have rational coefficients computable from $s$ and $t$,
so their union restricts to the required permutation of $\mathbb Q$.
\end{proof}

\begin{proof}[Proof of Lemma~\ref{lem:swaps}]
Use the permutations of Lemma~\ref{lem:column-colors}. For a Borel
set $B$, write $q=\lambda(B)$ and let
$N(z)=\#\{s:L_s z\in B\}$ count the children of $z$ in $B$. Each child
has distribution $\lambda$, so $\mathbb E N=64q$. We shall bound the
variance $\operatorname{Var}(N)=\mathbb E[(N-64q)^2]$, where the
expectation is over $z$.

% For example, let $B$ consist of the reals whose bits at three specified
% positions in column $h$ are all $1$. For each of the $63$ colors $s$ different from the
% color of $h$, child $s$ reads its three bits from a parent column of
% color $s$. For these $63$ choices of $s$, the events $L_s z\in B$ are
% independent because they depend on disjoint sets of parent bits. When
% $B$ depends on several columns, different children can read some of
% the same parent bits.

\emph{A special case.} First suppose membership in $B$
is determined by finitely many bit positions. Fix such a set of positions
and call them the relevant positions. Reveal their bits one column at a time, from
left to right. At each step the conditional probability of $B$ is the
fraction of assignments of the remaining relevant bits for which $B$
holds. It starts at $q$ and ends at
$1_B(z)$, which equals $1$ if $z\in B$ and $0$ otherwise. Averaging the
new conditional probability over the possible values of the bits just
revealed gives the previous probability. Thus each change has mean zero
given the earlier bits. The product of two changes at distinct steps
has mean zero as well, since the earlier change is known by the later step.
Let $v_s$ be the expected sum of squared changes at columns of color $s$,
and set $v=q(1-q)$. Squaring the sum of all changes and taking expectations gives
\[
 \sum_s v_s=\mathbb E[(1_B(z)-q)^2]=q(1-q)=v .
\]

Form the finite list of parent columns
containing bits needed to decide any of the events $L_s z\in B$, in
increasing order. Write $c_i$ for the $i$th column and $r_i$ for its
color. At step $i$, reveal all the needed bits in $c_i$.
Let $\Delta_{s,i}$ be the conditional probability of
$L_s z\in B$ after step $i$ minus its conditional probability just
before that step. Given the earlier bits, this change averages to zero.
Consequently $\mathbb E[\Delta_{s,i}\Delta_{t,j}]=0$ for $i<j$, even
when $s\ne t$, since $\Delta_{s,i}$ is known before step $j$.

For child $s$, the relevant columns appear in increasing order because
$p_s$ is increasing. Bits revealed only for other children are independent
of this child's relevant bits. Since $L_s z$ has the same distribution
as $z$, the expected sum of squared changes for the columns of color $t$
in child $s$ is precisely $v_t$, as for one real. By
Lemma~\ref{lem:column-colors}, the steps with $r_i=s$ reveal exactly
those relevant columns of child $s$ whose color differs from $s$. The steps
with $r_i\ne s$ reveal its relevant columns of color $s$. Thus for
each fixed child $s$,
\[
 \sum_{i:\,r_i=s}\mathbb E[\Delta_{s,i}^2]=v-v_s,
 \qquad
 \sum_{i:\,r_i\ne s}\mathbb E[\Delta_{s,i}^2]=v_s .
\]

At step $i$, write
$X_i=\Delta_{r_i,i}$ for the change in the conditional probability for
child $r_i$ and $Y_i=\sum_{s\ne r_i}\Delta_{s,i}$ for the sum of the
changes for the other children. By Cauchy--Schwarz, $Y_i^2$ is at
most $63$ times the sum of the squares of its $63$ terms. Summing over
the steps and using the two sums for each child gives
\[
 \sum_i\mathbb E[X_i^2]=\sum_s(v-v_s)=63v,\qquad
 \sum_i\mathbb E[Y_i^2]\le63\sum_s v_s=63v.
\]
For child $s$ the changes sum to $1_B(L_s z)-q$. Summing over $s$
gives $N-64q=\sum_i(X_i+Y_i)$. When we square this sum, terms from
different steps have expected product zero. Hence
\[
 \operatorname{Var}(N)=\sum_i\mathbb E[(X_i+Y_i)^2]
 \le 2\sum_i\mathbb E[X_i^2]+2\sum_i\mathbb E[Y_i^2]\le252v.
\]

\begin{samepage}
\emph{The general case.} We now pass to an arbitrary Borel set $B$. The variance bound holds for every finite union of cylinders, whatever
its measure. For a Borel set $B$, take finite unions of cylinders $B_j$
with $\lambda(B_j\mathbin{\triangle}B)\to0$ as in Section~\ref{sec:prelim}.
Then $\lambda(B_j)\to q$. Let $N_j$ count the children in $B_j$.
For $N_j$ to differ from $N$, at least one child must belong to
$B_j\mathbin{\triangle}B$. This has probability at most
$64\lambda(B_j\mathbin{\triangle}B)$, since each child has distribution
$\lambda$. Since $0\le N_j,N\le64$, we have
$\mathbb E N_j\to\mathbb E N$ and $\mathbb E[N_j^2]\to\mathbb E[N^2]$.
Passing to the limit gives $\operatorname{Var}(N)\le252q(1-q)$.\par
\end{samepage}

If $q\le1/8$, then $64q\le8$. Whenever $N\ge32$, the squared
deviation $(N-64q)^2$ is at least $24^2$. Taking expectations gives
\[
 \lambda\{z:N(z)\ge32\}\le\frac{\operatorname{Var}(N)}{24^2}
 \le\frac{252q}{24^2}=\frac7{16}q\le\frac q2 .
 \qedhere
\]
\end{proof}

\begin{proof}[Proof of the Main Theorem]
In $\mathsf{ZF}+\mathsf{DC}$, Lemma~\ref{lem:direct-range} gives Range Cofinality. Theorem~\ref{thm:two-copy} then gives $E\not\le_B(\equiv_T)$. Hence Turing equivalence is not universal.
\end{proof}

\par\penalty0
\begin{samepage}
\paragraph{AI statement}
I used OpenAI model GPT 6.2 Astra to obtain the proof and for drafting the manuscript. The model was prompted to run in a specific autoresearch loop, the details of which might have helped in discovering the proof. The initial version of the proof was virtually unreadable. The current version is the effect of some human-guided effort to simplify the argument and to make the presentation clearer.   \par
\end{samepage}

\end{document}